\documentclass[12pt,a4paper,reqno]{amsart}
\usepackage{relsize, enumerate}
\usepackage{hyperref}\hypersetup{linktocpage}

\usepackage{amsmath,amsfonts,amssymb,amsthm,amscd}
\usepackage{xcolor}
\usepackage{comment}
\usepackage{graphicx}

\usepackage{geometry}
\makeatletter
\newcommand*{\rom}[1]{\expandafter\@slowromancap\romannumeral #1@}
\makeatother

\numberwithin{equation}{section}

\newcommand{\Pc}{{\mathcal P}}

\newcommand{\Z}{{\mathbb Z}}
\newcommand{\Q}{{\mathbb Q}}

\def\({\left(}
\def\){\right)}

\newtheorem{theorem}{Theorem}[section]

\newtheorem{lemma}[theorem]{Lemma}

\theoremstyle{definition}

\theoremstyle{remark}
\newtheorem{remark}[theorem]{Remark}

\theoremstyle{plain}
\newtheorem{thmL}{Theorem}

\makeatletter
\@addtoreset{section}{part}
\makeatother

\usepackage[T1]{fontenc}
\usepackage{lmodern,booktabs,microtype}
\begin{document}
\title[A refinement of Angl\`es' bound]
{An elementary refinement of Angl\`es' bound\\
for Iwasawa $\lambda$-invariant}

\author{Luke Jin}
\address{Caltech, Division of PMA,
1200 E California Blvd, Pasadena, CA 91125, USA}
\email{yjin5@caltech.edu}

\author{Jungwon Lee}
\email{jungwon@caltech.edu}

\date{\today}

\begin{abstract}
The Iwasawa invariants are fundamental arithmetic invariants that capture the distinctive regularity exhibited by the growth of class numbers in infinite towers of number fields. We present a refinement of Anglès' bound for the $\lambda$-invariant using Fourier Parseval's identity and cyclotomic norm estimates.
\end{abstract}

\maketitle
\setcounter{tocdepth}{1}
\tableofcontents

\section{Introduction}

Iwasawa theory studies the variation of arithmetic invariants in infinite towers of number fields. Let $F_\infty/F$ be a $\Z_p$-extension, where $\Z_p$ denotes the ring of $p$-adic integers, and let $F_n$ be its intermediate field with $[F_n:F]=p^n$. For the $p$-primary part of the ideal class group of $F_n$, Iwasawa's class number
formula states that
\begin{equation}\label{eq:iwasawa-growth}
 |\mathrm{Cl}(F_n)[p^\infty]|=p^{\mu p^n+\lambda n+\nu}\qquad(n\gg0)
\end{equation}
where $\mu,\lambda\geq0$ and $\nu\in\Z$ depend on the field extension. 

For the cyclotomic $\Z_p$-extension, i.e. $F_\infty=F \Q_\infty$, where $\Q_\infty$ denotes the unique $\Z_p$-extension of $\Q$, Iwasawa further proposed the vanishing of the $\mu$-invariant \cite{Iwasawa}. This has been a long standing central conjecture, and proved only for a few cases including the celebrated Ferrero--Washington theorem \cite{FW} when $F/\Q$ is abelian. In such a situation, the $\lambda$-invariant therefore determines the eventual linear growth of the $p$-adic valuation of the class number. 


\subsection{Angl\`es' bound}

We now restrict to $F=\Q(\zeta_p)$, where $p\geq5$ is prime, and its cyclotomic tower $F_n=\Q(\zeta_{p^{n+1}})$. The symmetries of the cyclotomic fields allow a finer study using
Dirichlet characters. Consider nontrivial even characters modulo $p$;
these are homomorphisms $\theta:(\Z/p\Z)^\times\to \Z_p^\times$ with
$\theta(-1)=1$. To such a character is attached an Iwasawa power series
\begin{equation} \label{def:iw-power-series}
 f_\theta(X)=\sum_{i \geq0}a_i X^i \in\Z_p[[X]],\qquad
 f_\theta((1+p)^s-1)=L_p(s,\theta) \qquad(s\in\Z_p)
\end{equation}
where $L_p$ denotes the Kubota--Leopoldt $p$-adic $L$-function. As $f_\theta \in \Z_p[[X]]$, by the Weierstrass preparation theorem, we have the cardinalities
\begin{align*}\label{eq:lambda}
\mu_\theta &= \max\{n \geq 0: f(X) \equiv 0 \pmod {p^n}\}, \\ 
 \lambda_\theta&=\min\{i \geq0:a_i \not\equiv0\pmod {p^{\mu_\theta+1}}\}.
\end{align*}
The abelian main conjecture, proved by Mazur and Wiles \cite{MW},
identifies these analytic invariants with the $\mu$, $\lambda$-invariant of the character
component of class group. 

Angl\`es \cite[Theorem~4.5]{Angles} obtained the uniform estimate
\[ 
 \lambda_\theta<\left(\frac{p-1}{2}\right)^{\varphi(p-1)}.
\]
His argument uses the $p$-adic Leopoldt transform to relate the order of $\overline{f_\theta}$ to congruences between sums of roots of unity. The last step is reduced to estimating the cyclotomic norms of polynomials with small integer coefficients briefly as follows. 

Throughout, set $m=(p-1)/2$, $n=2m$, $\zeta:=\zeta_{n}$, $K=\Q(\zeta)$, and the family of polynomials 
\[ \Pc_m:=\left\{ P(X)=\sum_{i=0}^{m-1} c_i X^i , c_i \in \{-1,0,1\}  \right\}  .\] 
For $P \in \Pc_m$, the norm $N_{K/\Q}(P(\zeta))$ takes an integer value. Fix an
embedding $K\hookrightarrow\Q_p$ and define
\[
n_p: = \max_{P\in\mathcal{P}_m}
v_p(P(\zeta))
\] where the valuation $v_p(p)=1$.
Angl{\`e}s' proof gives $\lambda_\theta<p^{n_p}$. Since $p$ splits completely in $K$, every nonzero $P(\zeta)$
satisfies $p^{v_p(P(\zeta))} \le |N_{K/\Q}(P(\zeta))|.$ Consequently,
\begin{equation}\label{eq:angles-bound}
\lambda_\theta
<
p^{n_p}
\le
\max_{P\in\mathcal{P}_m} |N_{K/\Q}(P(\zeta))|
\le m^{\varphi(n)}.
\end{equation}

\begin{remark}

As discussed by \cite[p.350]{Angles}, heuristic considerations suggest that the actual $\lambda$-invariants should be much smaller than this unconditional bound. Our numerical examples in Section \ref{sec:example} illustrate this gap.
\end{remark}

\subsection{The refinement}

Our observation will retain the reduction and improve the final bound using Fourier Parseval's identity and the cyclotomic norm estimates.

\begin{thmL}\label{thm:main}
For every $p \geq 5$, we have
\begin{equation}\label{eq:basic-bound}
 \lambda_\theta<\left(\frac{m^2}{\varphi(n)}\right)^{\varphi(n)/2}.
\end{equation}
Moreover, if $\ell$ is the smallest odd prime divisor of $m$, then
\begin{equation}\label{eq:refined-bound}
 \lambda_\theta<\left(\frac{m^2(1-\ell^{-2})}{\varphi(n)}\right)^{\varphi(n)/2}.
\end{equation}
\end{thmL}

The first bound improves \eqref{eq:angles-bound} by the factor $\varphi(n)^{-\varphi(n)/2}$.
The second supplies the additional factor $(1-\ell^{-2})^{\varphi(n)/2}$ when $m$ has an odd prime divisor based on a parity argument. The main point is that an elementary change in the final norm estimates improves the arithmetic bound, without improving the $p$-adic argument that precedes it.

\subsubsection*{Acknowledgement} 

The idea grew out of the Ma 160a Number Theory course at Caltech in Fall 2026, resulting in this short article. The numerical calculations in Section \ref{sec:example} were carried out with the assistance of ChatGPT-6 Astra.

\section{Proof of Theorem \ref{thm:main}} 

We begin by observing the following. Since $P\in\Z[X]$, the
conjugates of $P(\zeta)$ are the numbers $P(\zeta^a)$, $a\in(\Z/n\Z)^\times$. The Arithmetic Mean--Geometric Mean and Cauchy--Schwarz inequality give
\begin{align*}
|N_{K/\Q}(P(\zeta))|&=\prod_{a \in (\Z/n\Z)^\times} |P(\zeta^a)| \\
&\leq \left( \frac{\sum_{a \in (\Z/n\Z)^\times} |P(\zeta^a)| }{\varphi(n)} \right)^{\varphi(n)} \\
&\leq \left( \frac{\sum_{a \in (\Z/n\Z)^\times} |P(\zeta^a)|^2 }{\varphi(n)} \right)^{\varphi(n)/2} \tag{2.1}\label{eq:cs}. 
\end{align*}

\subsection{Parseval's identity}

Now \eqref{eq:cs} reduces the problem to bounding the averaging values
\[ \sum_{a \in (\Z/n\Z)^\times} |P(\zeta^a)|^2 . \]
Note that for $(a, n)=1$, $a$ is odd since $n=2m$, i.e. all the primitive $n$-th roots of unity are contained in the odd node set
\[ \{\zeta, \zeta^3, \zeta^5, \cdots, \zeta^{2m-1}\} . \] 

\begin{lemma} \label{lem:parseval}
For $P \in \mathcal{P}_m$, we have
\[ \sum_{a=0}^{m-1} |P(\zeta^{2a+1})|^2 = m \sum_{i=0}^{m-1} |c_i|^2. \]
\end{lemma}
\begin{proof}
Evaluate $P$ at the odd node: 
\[ P(\zeta^{2a+1})=\sum_{i=0}^{m-1} c_i (\zeta^{2a+1})^i= \sum_{i=0}^{m-1} c_i \zeta^i (\zeta^2)^{ai} .\] 
Then we have
\begin{align*}
\sum_{a=0}^{m-1} |P(\zeta^{2a+1})|^2 &=\sum_{a=0}^{m-1} \left| \sum_{i=0}^{m-1} c_i \zeta^i (\zeta^2)^{ai}  \right|^2 \\ &=\sum_{i,j=0}^{m-1} c_i \overline{c_j} \zeta^i \overline{\zeta^j} \underbrace{\sum_{a=0}^{m-1} (\zeta^{2})^{a(i-j)}}_{(*)}.
\end{align*}
By the Fourier orthogonality, the sum (*) equals $m$ if $i=j$, and 0 otherwise. Thus all the cross terms vanish so that 
\[ \sum_{a=0}^{m-1} |P(\zeta^{2a+1})|^2=m \sum_{i=0}^{m-1} |c_i \zeta^i|^2=m \sum_{i=0}^{m-1} |c_i|^2. \]
\end{proof}
Therefore, by Lemma \ref{lem:parseval}, we have an improved bound \eqref{eq:basic-bound} 
\[ \lambda_\theta \leq \left( \frac{m^2}{\varphi(n)} \right)^{\varphi(n)/2} < m^{\varphi(n)}. \]

\subsection{Removing non-primitive roots}

Note that if $m$ is a power of 2, then every odd integer $a$ is coprime to $m$, i.e. 
\[ \{ \mbox{odd Fourier nodes} \}=\{ \mbox{primitive $2m$-th roots of unity} \}. \]

However, if $m$ is divisible by some primes, then there are odd nodes which are not primitive roots. In such case, the bound could be further refined according to this arithmetic input.


\begin{theorem} \label{thm:final}
Let $\ell$ be an odd prime. Then
\[
|N_{K/\Q} (P(\zeta))|
\le
\begin{cases}
\displaystyle
\left(\frac{m^2}{\varphi(n)}\right)^{\varphi(n)/2}
& \text{if } m=2^s, \\
\displaystyle
\left(\frac{m^2-m^2/\ell^2}{\varphi(n)}\right)^{\varphi(n)/2}
& \text{if } \ell \mid m.
\end{cases}
\]
\end{theorem}

\begin{proof}

We proceed as follows.
\medskip

\noindent\textbf{Step 1: $m=2^s$.}
Here an integer $a$ is coprime to $2m$ if and only if $a$ is odd. So the primitive
$2m$-th roots of unity are exactly the $m$ odd nodes
$\zeta,\zeta^3,\dots,\zeta^{2m-1}$, and there are no non-primitive odd nodes.
Lemma~\ref{lem:parseval} and $|c_i|\le 1$ give
\[
\sum_{a\in(\Z/2m\Z)^\times}|P(\zeta^a)|^2=\sum_{a=0}^{m-1}|P(\zeta^{2a+1})|^2=m\sum_{i=0}^{m-1}|c_i|^2\le m\cdot m=m^2 .
\]
Substituting this into \eqref{eq:cs} gives the first case.

\medskip

\noindent\textbf{Step 2: $\ell \mid m$.}
Write $m=\ell m'$.

\smallskip
\noindent\emph{Counting non-primitive nodes.}
An odd node $\zeta^a$ ($a$ odd, $1\le a \le 2m-1$) is primitive if and only if
$(a,2m)=1$, that is, $(a,m)=1$. In particular $\zeta^a$ is not primitive when $\ell \mid a$.
The odd multiples of $\ell$ in $[1,2m-1]$ are $a=\ell j$ with $j$ odd and $1\le j\le 2m'-1$,
so there are exactly $m'=m/\ell$ of them. Let
\[
N_\ell:=\{\,a:\ 1\le a\le 2m-1,\ a \text{ is odd},\ \ell \nmid a\,\},\qquad |N_\ell|=m-m'.
\]
Every primitive exponent lies in $N_\ell$. Now set 
\begin{equation}\label{eq:gamma-def}
\gamma_\ell(P):=\sum_{a\in N_\ell}|P(\zeta^a)|^2=\sum_{a:\mathrm{odd}}|P(\zeta^a)|^2-\sum_{a:\mathrm{odd} \atop \ell|a}|P(\zeta^a)|^2,
\end{equation}
then $\sum_{a\in(\Z/2m\Z)^\times}|P(\zeta^a)|^2 \leq \gamma_\ell(P)$ since the omitted terms are non-negative.

By Lemma~\ref{lem:parseval}, the first sum in \eqref{eq:gamma-def} equals $m\sum_i|c_i|^2$.
For the second sum, put $\eta:=\zeta^\ell$. This is a primitive $2m'$-th root of unity with
$\eta^{m'}=-1$. Write $i=r+m't$ with $0\le r\le m'-1$ and $0\le t\le \ell-1$. For odd $j$,
\[
(\zeta^{\ell j})^{i}=\eta^{jr}\,(\eta^{m'})^{jt}=\eta^{jr}(-1)^{jt}=\eta^{jr}(-1)^{t}.
\]
Hence $P(\zeta^{\ell j})=Q(\eta^j)$, where
\[
Q(X):=\sum_{r=0}^{m'-1}d_r X^r,\qquad d_r:=\sum_{t=0}^{\ell-1}(-1)^t\,c_{r+m't}.
\]
The points $\eta^j$, where $j$ is odd, are the odd nodes of level $m'$ and $\deg Q<m'$.
The proof of Lemma~\ref{lem:parseval} uses only these two facts, so it applies with
$(m',\eta,Q)$ in place of $(m,\zeta,P)$:
\[
\sum_{\substack{j=1\\ j: \mathrm{odd}}}^{2m'-1}|P(\zeta^{\ell j})|^2
=\sum_{b=0}^{m'-1}|Q(\eta^{2b+1})|^2=\frac{m}{\ell}\sum_{r=0}^{m'-1}|d_r|^2 .
\]
Therefore
\begin{equation}\label{eq:gamma}
\gamma_\ell(P)=m\sum_{i=0}^{m-1}|c_i|^2-\frac{m}{\ell}\sum_{r=0}^{m'-1}|d_r|^2 .
\end{equation}

\medskip
\noindent\emph{Step 2(a): the maximum of $\gamma_\ell$ is attained with all coefficients nonzero.} \smallskip

Since $\mathcal{P}_m$ is finite, $\gamma_\ell$ attains a maximum on it. Suppose $c_j=0$
for some $j$, and set $P^{\pm}(X):=P(X)\pm X^j$. Both lie in $\mathcal{P}_m$: the only change
is that the $j$-th coefficient becomes $\pm1$. For $|z|=1$, the parallelogram law
$|u+v|^2+|u-v|^2=2|u|^2+2|v|^2$ with $u=P(z)$ and $v=z^j$ gives
\[
|P^{+}(z)|^2+|P^{-}(z)|^2=2|P(z)|^2+2 .
\]
Summing over $z=\zeta^a$, $a\in N_\ell$, and averaging the two choices $c_j=1$ and $c_j=-1$:
\[
\frac{\gamma_\ell (P^{+})+\gamma_\ell (P^{-})}{2}=\gamma_\ell(P)+|N_\ell|=\gamma_\ell(P)+m-\frac{m}{\ell}>\gamma_\ell(P).
\]
So at least one of $P^{+},P^{-}$ satisfies $\gamma_\ell(P^{\pm})>\gamma_\ell(P)$. Repeat this
once for each zero coefficient. Every $P\in\mathcal{P}_m$ then yields some $P^*$ with
all coefficients in $\{\pm1\}$ and $\gamma_\ell(P^*)\ge\gamma_\ell(P)$. Hence
\[
\max_{P\in\mathcal{P}_m}\gamma_\ell(P)=\max_{\substack{P\in\mathcal{P}_m\\ c_i=\pm1, \forall i}}\gamma_\ell(P).
\]

\smallskip
\noindent\emph{Step 2(b): bounding $\gamma_\ell$ when all $c_i=\pm1$.} \smallskip

Now $\sum_i|c_i|^2=m$. Each $d_r$ is a sum of $\ell$ terms $\pm1$, so $d_r\equiv \ell \equiv1\pmod 2$
because $\ell$ is odd. In particular, we have  $|d_r|\ge1$, so $\sum_r|d_r|^2\ge m'=m/\ell$.
By \eqref{eq:gamma},
\[
\gamma_\ell(P)\le m\cdot m-\frac{m}{\ell}\cdot\frac{m}{\ell}=m^2-\frac{m^2}{\ell^2}.
\]

\smallskip
\noindent\emph{Conclusion.}
By \eqref{eq:gamma-def} and Steps 2(a)--(b), every $P\in\mathcal{P}_m$ satisfies
\[
\sum_{a\in(\Z/2m\Z)^\times}|P(\zeta^a)|^2\le\gamma_\ell(P)\le\max_{P \in \mathcal{P}_m}\gamma_\ell(P) \le m^2-\frac{m^2}{\ell^2}.
\]
Substituting this into \eqref{eq:cs} gives the second case.
\end{proof}

\section{Numerical examples} \label{sec:example}

Let $p$, $m=(p-1)/2$ be as above, and put $d=\varphi(p-1)$. We compare Angl{\`e}s' bound $A(p)=m^d$ with our estimates in Theorem \ref{thm:final}:
\[
C_0(p)=\left(\frac{m^2}{d}\right)^{d/2},
\qquad
C_1(p)=
\left(\frac{m^2(1-\ell^{-2})}{d}\right)^{d/2}
\]
where $\ell$ is the smallest odd prime divisor of $m$.
When $m$ is a power of $2$, we have $C_1(p)=C_0(p)$. 

Further, combining the reduction in \eqref{eq:angles-bound} with our norm estimates gives:
\begin{equation} \label{pf:angles}
\lambda_\theta
<
p^{\lfloor\log_p C_i(p)\rfloor}
\qquad (i=0,1)
\end{equation}
where $\log_p x=\log x/\log p$ is the real logarithm.

The following table compares the actual character $\lambda$-invariants with Anglès' bound and our refinements. Here the maximum is taken over nontrivial even characters modulo $p$. The last two columns give the bounds through \eqref{pf:angles}. The new bounds are substantially smaller, although they still remain far above the actual values in these examples.

\begin{table}[htbp]
\centering
\small
\renewcommand{\arraystretch}{1.2}
\begin{tabular}{c c c c c c c}
\hline
$p$ & $\max_\theta\lambda_\theta$
& $A(p)$ & $C_0(p)$ & $C_1(p)$
& From $C_0$ & From $C_1$ \\
\hline
$13$ & $0$ & $6^4$ & $9^2$ & $8^2$
& $\lambda_\theta<13$ & $\lambda_\theta<13$ \\
$37$ & $1$ & $18^{12}$ & $27^6$ & $24^6$
& $\lambda_\theta<37^5$ & $\lambda_\theta<37^5$ \\
$73$ & $0$ & $36^{24}$ & $54^{12}$ & $48^{12}$
& $\lambda_\theta<73^{11}$ & $\lambda_\theta<73^{10}$ \\
\hline
\end{tabular}
\label{tab:bounds}
\end{table}

For $p=13$, the primitive node bound is at most
$6^2-(6/3)^2=32$, giving
\[
A(13)=1296,
\qquad
C_0(13)=81,
\qquad
C_1(13)=\left(\frac{32}{4}\right)^2=64.
\]
As $13\le64<13^2$, the refined estimate yields
$\lambda_\theta<13$.
In fact, all the nontrivial even character $\lambda$-invariants are zero in this example.

For $p=37$, the three bounds are
\[
\begin{aligned}
A(37)&=18^{12}
      =1{,}156{,}831{,}381{,}426{,}176,\\
C_0(37)&=27^6=387{,}420{,}489,\\
C_1(37)&=24^6=191{,}102{,}976.
\end{aligned}
\]
Both our Fourier bounds lie in $[37^5,37^6)$ and therefore give
$\lambda_\theta<37^5$.
The actual invariants, however, satisfy
\[
\lambda_{\theta_{32}}=1,
\qquad
\lambda_{\theta_k}=0
\quad
(2\le k\le34,\ k\text{ even},\ k\ne32)
\]
where $\theta_k:(\Z/p\Z)^\times
\to\Z_p^\times$ is the unique character satisfying $\theta_k(a)\equiv a^k\pmod p.$

Finally, $p=73$ illustrates a refinement that survives
rounding. Here 
\[
C_0(73)=54^{12},
\qquad
C_1(73)=48^{12}.
\]
The exact comparisons
\[
73^{11}\le54^{12}<73^{12},
\qquad
73^{10}\le48^{12}<73^{11}
\]
show that the refined estimate improves the upper bound from $73^{11}$ to $73^{10}$.
These examples exhibit both the improvement in the uniform
bounds and the substantial gap that can remain between
such bounds and the actual character invariants.

\begin{remark}

The actual values can be checked using the interpolation formula for the Iwasawa power series \eqref{def:iw-power-series}:
\[
f_{\theta_k}((1+p)^{1-n}-1)
=
-(1-p^{n-1})\frac{B_n}{n},
\qquad
n\ge2,\quad n\equiv k\pmod{p-1}
\]
where $B_n$ denotes the Bernoulli number defined by \[
\frac{t}{e^t-1}
=
\sum_{n\ge0}B_n\frac{t^n}{n!}.
\]

Taking $n=k$ and reducing modulo $p$ gives $f_{\theta_k}(0)\equiv-\frac{B_k}{k}\pmod p$. Hence a nonzero residue implies $\lambda_{\theta_k}=0$. The exact Bernoulli number calculations show that these residues
are nonzero for every relevant $k$ when $p=13$ or $p=73$, and for every relevant $k$ except $32$ when $p=37$.

\end{remark}

\bibliographystyle{alpha}
\bibliography{rmk-angles}

\end{document}